\documentclass[12pt]{article}
\usepackage[utf8]{inputenc}
\usepackage{lmodern}
\usepackage{amsmath,amssymb,amsthm}

\newtheorem{theorem}{Theorem}[section]
\newtheorem{lemma}[theorem]{Lemma}

\newtheorem{maintheorem}{Theorem}

\theoremstyle{remark}

\DeclareMathOperator{\Core}{Core}
\DeclareMathOperator{\Aut}{Aut}
\DeclareMathOperator{\SL}{SL}
\DeclareMathOperator{\PSL}{PSL}

\title{On a problem regarding the sum of element orders of finite non-cyclic groups}
\author{Marius T\u arn\u auceanu}
\date{November 19, 2026}

\begin{document}

\maketitle

\begin{abstract}
In this note, we address the open problem posed in our previous paper \cite{T2020} concerning the classification of finite groups $G$ for which $\psi''(G) = \frac{\psi(G)}{|G|^2}$ attains the critical values $\frac{7}{16}, \frac{27}{64}, \frac{13}{36}, \frac{31}{144}$, and $\frac{211}{3600}$. We provide a complete classification for all non-cyclic groups in the first four cases, prove that $A_5$ is the unique non-solvable group in the fifth case, and discuss the arithmetic obstructions in the cyclic and general solvable cases.
\end{abstract}

{\small
\noindent
{\bf MSC2020\,:} Primary 20D60; Secondary 20D10, 20D15, 20F16, 20F18.

\noindent
{\bf Key words\,:} group element orders, cyclic groups, abelian groups, nilpotent groups, supersolvable groups, solvable groups.}

\section{Introduction}

Let $G$ be a finite group. In 2009, H. Amiri, S.M. Jafarian Amiri and I.M. Isaacs introduced in their paper \cite{A2009} the function
\[
\psi(G)=\sum_{x\in G}o(x),
\]
where $o(x)$ denotes the order of $x$ in $G$. Since then many authors have studied the properties of this function and its relations with the structure of $G$. Many other functions that are connected to $\psi(G)$ have been also studied, such as the normalized function
\[
\psi''(G) = \frac{\psi(G)}{|G|^2}.
\]
The following structural criteria were established:

\begin{maintheorem}[{\cite[Theorem 1.1]{T2020}}]\label{thm:main2020}
Let $G$ be a finite group. The following hold:
\begin{enumerate}
    \item[(a)] If $\psi''(G) > \frac{7}{16} = \psi''(C_2 \times C_2)$, then $G$ is cyclic.
    \item[(b)] If $\psi''(G) > \frac{27}{64} = \psi''(Q_8)$, then $G$ is abelian.
    \item[(c)] If $\psi''(G) > \frac{13}{36} = \psi''(S_3)$, then $G$ is nilpotent.
    \item[(d)] If $\psi''(G) > \frac{31}{144} = \psi''(A_4)$, then $G$ is supersolvable.
    \item[(e)] If $\psi''(G) > \frac{211}{3600} = \psi''(A_5)$, then $G$ is solvable.
\end{enumerate}
\end{maintheorem}

The natural open problem raised in \cite{T2020} is to determine all finite groups $G$ for which $\psi''(G)$ equals $\frac{7}{16}, \frac{27}{64}, \frac{13}{36}, \frac{31}{144}$, or $\frac{211}{3600}$. Our main result solves this problem for non-cyclic groups in the first four cases and for non-solvable groups in the fifth case.

\begin{theorem}\label{thm:main}
Let $G$ be a finite group. The following hold:
\begin{enumerate}
    \item[(a)] If $G$ is non-cyclic, then $\psi''(G) = \frac{7}{16}$ if and only if $G \cong C_2 \times C_2$.
    \item[(b)] If $G$ is non-cyclic, then $\psi''(G) = \frac{27}{64}$ if and only if $G \cong Q_8$.
    \item[(c)] If $G$ is non-cyclic, then $\psi''(G) = \frac{13}{36}$ if and only if $G \cong S_3$.
    \item[(d)] If $G$ is non-cyclic, then $\psi''(G) = \frac{31}{144}$ if and only if $G \cong A_4$.
    \item[(e)] If $G$ is non-solvable, then $\psi''(G) = \frac{211}{3600}$ if and only if $G \cong A_5$.
\end{enumerate}
\end{theorem}

Note that for cyclic groups $G \cong C_n$ with $n = \prod_{i=1}^k p_i^{n_i}$, \cite[Lemma 1.2]{T2020} gives
\[
\psi''(C_n) = \prod_{i=1}^k \frac{p_i^{2n_i+1}+1}{p_i^{2n_i}(p_i+1)}.
\]
Solving $\psi''(C_n) = c$ for $c \in \left\{\frac{7}{16}, \frac{27}{64}, \frac{13}{36}, \frac{31}{144}, \frac{211}{3600}\right\}$ reduces to an exponential diophantine equation in an unbounded number of prime variables $k$. Because the set $\{\psi''(C_n) \mid n \in \mathbb{N}^*\}$ is dense in $[0,1]$ and $\prod_{i=1}^\infty \frac{p_i}{p_i+1} = 0$, no upper bound on $k$ is immediately available. The same arithmetic obstruction applies to solvable non-cyclic groups for $c = \frac{211}{3600}$: for instance, taking $G = S_3 \times C_n$ with $\gcd(6, n) = 1$, the equation $\psi''(G) = \frac{211}{3600}$ becomes equivalent to $\psi''(C_n) = \frac{211}{1300}$.

Most of our notation is standard and will usually not be repeated here. Elementary concepts and results on group theory can be found in \cite{I2008}.

\section{Proof of the main result}

We first recall three elementary properties of $\psi''$ that will be used throughout our proof (see \cite[Proposition 2.6]{HLM2018b} and \cite[Lemma 2.2(3)]{HLM2018a}).

\begin{lemma}\label{lem:prelim}
Let $G$ be a non-trivial finite group. Then:
\begin{enumerate}
    \item[(1)] \textbf{Strict monotonicity on proper quotients:} For any $H \triangleleft G$, we have $\psi''(G) \leq \psi''(G/H)$, with equality if and only if $H = 1$.
    \item[(2)] \textbf{Coprime multiplicativity:} If $G = A \times B$ with $\gcd(|A|, |B|) = 1$, then $\psi''(G) = \psi''(A)\psi''(B)$. In particular, if $A \neq 1$ and $B \neq 1$, then $\psi''(G) < \psi''(A)$ since $\psi''(B) < 1$.
    \item[(3)] \textbf{Maximum order bound:} There exists $x \in G$ such that $[G : \langle x \rangle] < \frac{1}{\psi''(G)}$.
\end{enumerate}
\end{lemma}

We are now able to prove our main result.

\begin{proof}[Proof of Theorem~\ref{thm:main}]
Clearly, the groups $C_2 \times C_2$, $Q_8$, $S_3$, $A_4$ and $A_5$ satisfy the respective equalities in (a)--(e). We prove the converse implications separately.

\medskip
\noindent\textbf{(a)} Assume that $G$ is non-cyclic and $\psi''(G) = \frac{7}{16}$. Since $\frac{7}{16} > \frac{13}{36}$, Theorem~\ref{thm:main2020}(c) implies that $G$ is nilpotent. Write $G = P_1 \times P_2 \times \dots \times P_k$ as the direct product of its Sylow subgroups, where $|P_i| = p_i^{a_i}$. Since $G$ is non-cyclic, at least one Sylow subgroup, say $P_1$, is non-cyclic.

By \cite[Theorem B]{HLM2018a}, for any non-cyclic $p_1$-group $P_1$, we have $\psi(P_1) \leq f(p_1)\psi(C_{p_1^{a_1}})$, where $f(q) = \frac{[(q^2-1)q+1](q+1)}{q^5+1}$ is strictly decreasing on $[2, \infty)$. If $p_1 \geq 3$, then
\[
\psi''(P_1) \leq f(3)\psi''(C_{3^{a_1}}) = \frac{13}{61} \cdot \frac{3^{2a_1+1}+1}{4 \cdot 3^{2a_1}} \leq \frac{13}{61} \cdot \frac{28}{36} < \frac{7}{16},
\]
contradicting $\psi''(G) \leq \psi''(P_1)$. Hence $p_1 = 2$.

Furthermore, since $\psi''(G) = \frac{7}{16} > \frac{1}{3}$, \cite[Lemma 2.1]{T2020} implies that $G$ possesses a cyclic subgroup of index $2$, so $P_1$ has a cyclic maximal subgroup. By the explicit formulas in the proof of \cite[Lemma 2.2]{T2020}, for any non-cyclic $2$-group $P_1$ with a cyclic maximal subgroup, we have:
\begin{itemize}
    \item $\psi''(C_2 \times C_{2^{n-1}}) = \frac{2^{2n}+5}{3 \cdot 2^{2n}}$ ($n \geq 2$), which equals $\frac{7}{16}$ for $n=2$ ($C_2 \times C_2$) and is at most $\frac{69}{192} < \frac{7}{16}$ for $n \geq 3$;
    \item $\psi''(M(2^n)) = \frac{1}{2^n} \leq \frac{1}{16} < \frac{7}{16}$ ($n \geq 4$);
    \item $\psi''(D_{2^n}) = \frac{2^{2n-1}+3\cdot 2^n+1}{3\cdot 2^{2n}} \leq \frac{57}{192} < \frac{7}{16}$ ($n \geq 3$);
    \item $\psi''(Q_{2^n}) = \frac{2^{2n-1}+3\cdot 2^{n+1}+1}{3\cdot 2^{2n}} \leq \frac{27}{64} < \frac{7}{16}$ ($n \geq 3$);
    \item $\psi''(S_{2^n}) = \frac{2^{2n-1}+9\cdot 2^{n-1}+1}{3\cdot 2^{2n}} \leq \frac{201}{768} < \frac{7}{16}$ ($n \geq 4$).
\end{itemize}
Thus $\psi''(P_1) \leq \frac{7}{16}$, with equality if and only if $P_1 \cong C_2 \times C_2$. By Lemma~\ref{lem:prelim}(2), $\psi''(G) = \frac{7}{16}$ forces $k = 1$ and $G \cong C_2 \times C_2$.

\medskip
\noindent\textbf{(b)} Assume that $G$ is non-cyclic and $\psi''(G) = \frac{27}{64}$. Since $\frac{27}{64} > \frac{13}{36}$, $G$ is nilpotent by Theorem~\ref{thm:main2020}(c). Moreover, $\frac{27}{64} > \frac{1}{3}$ implies by \cite[Lemma 2.1]{T2020} that $G$ has a cyclic subgroup of index $2$. Hence $G = P_1 \times C_m$ with $m$ odd, where $P_1$ is a non-cyclic $2$-group having a cyclic maximal subgroup.

Inspecting the values from \cite[Lemma 2.2]{T2020} listed in (a), the only possibilities with $\psi''(P_1) \geq \frac{27}{64}$ are $P_1 \cong C_2 \times C_2$ and $P_1 \cong Q_8$.
\begin{itemize}
    \item If $P_1 \cong C_2 \times C_2$, then $\frac{7}{16}\psi''(C_m) = \frac{27}{64}$, so $\psi''(C_m) = \frac{27}{28}$. However, for any odd $m > 1$, $\psi''(C_m) \leq \psi''(C_3) = \frac{7}{9} < \frac{27}{28}$, a contradiction.
    \item If $P_1 \cong Q_8$, then $\frac{27}{64}\psi''(C_m) = \frac{27}{64}$ gives $\psi''(C_m) = 1$, so $m = 1$ and $G \cong Q_8$.
\end{itemize}

\medskip
\noindent\textbf{(c)} Assume that $G$ is non-cyclic and $\psi''(G) = \frac{13}{36}$. We consider two cases according to whether $G$ is nilpotent or not.

\textbf{Case 1: $G$ is not nilpotent.} Since $\psi''(G) = \frac{13}{36} > \frac{1}{3}$, \cite[Lemma 2.1]{T2020} yields an element $x \in G$ with $[G : \langle x \rangle] = 2$. Following the proof of Theorem~\ref{thm:main2020}(c) in \cite{T2020}, $G$ decomposes as $G = C_m \rtimes H$, where $m$ is odd, $H$ is a Sylow $2$-subgroup of $G$, and $\langle x \rangle$ contains a cyclic normal subgroup $M$ of index $2$ in $H$. Since $G$ is non-nilpotent, there exists a prime power $p_i^{n_i} \parallel m$ such that $C_{p_i^{n_i}} \rtimes H$ is non-trivial. Let $N \triangleleft G$ be the normal subgroup generated by $M$ and the Sylow subgroups of $C_m$ coprime to $p_i$. Then $G/N \cong C_{p_i^{n_i}} \rtimes C_2$ is a non-trivial semidirect product. By Lemma~\ref{lem:prelim}(1) and \cite[Lemma 2.3]{T2020},
\[
\frac{13}{36} = \psi''(G) \leq \psi''(G/N) = \psi''(C_{p_i^{n_i}} \rtimes C_2) \leq \frac{13}{36}.
\]
Strict monotonicity in Lemma~\ref{lem:prelim}(1) forces $N = 1$, and \cite[Lemma 2.3]{T2020} implies $p_i = 3$ and $n_i = 1$, whence $G \cong S_3$.

\textbf{Case 2: $G$ is nilpotent.} Then $G = P_1 \times C_m$ with $m$ odd and $P_1$ a non-cyclic $2$-group with a cyclic maximal subgroup. By \cite[Lemma 2.2(c)]{T2020}, if $\psi''(P_1) > \frac{13}{36}$, then $P_1 \in \{C_2 \times C_2, Q_8\}$.
\begin{itemize}
    \item If $P_1 \cong C_2 \times C_2$, then $\psi''(C_m) = \frac{13}{36} \cdot \frac{16}{7} = \frac{52}{63} > \frac{7}{9} = \psi''(C_3)$, impossible for odd $m > 1$.
    \item If $P_1 \cong Q_8$, then $\psi''(C_m) = \frac{13}{36} \cdot \frac{64}{27} = \frac{208}{243} > \frac{7}{9} = \psi''(C_3)$, again impossible.
\end{itemize}
If $\psi''(P_1) \leq \frac{13}{36}$, the explicit formulas for $\psi''(P_1)$ in \cite[Lemma 2.2]{T2020} have reduced denominators of the form $2^a$ or $3 \cdot 2^a$ with $a \geq 5$ (specifically, $\frac{69}{192} = \frac{23}{64}$, $\frac{1}{2^n}$ with $n \geq 4$, $\frac{57}{192} = \frac{19}{64}$, $\frac{225}{768} = \frac{75}{256}$, etc.). Since $\psi''(C_m) \leq 1$, no such value can equal $\frac{13}{36}$. Thus no nilpotent non-cyclic solutions exist.

\medskip
\noindent\textbf{(d)} Assume that $G$ is non-cyclic and $\psi''(G) = \frac{31}{144}$. We distinguish two cases depending on whether $G$ is supersolvable.

\textbf{Case 1: $G$ is not supersolvable.} Suppose $G$ contains a non-trivial cyclic normal subgroup $C$. By Lemma~\ref{lem:prelim}(1), $\psi''(G/C) > \psi''(G) = \frac{31}{144}$, so $G/C$ is supersolvable by Theorem~\ref{thm:main2020}(d). Since cyclic-by-supersolvable groups are supersolvable, $G$ would be supersolvable, a contradiction. Hence $G$ has no non-trivial cyclic normal subgroups.

By Lemma~\ref{lem:prelim}(3), there exists $x \in G$ such that $[G : \langle x \rangle] < \frac{144}{31}$, so $[G : \langle x \rangle] \in \{1, 2, 3, 4\}$. Since $\Core_G(\langle x \rangle)$ is a cyclic normal subgroup of $G$, we have $\Core_G(\langle x \rangle) = 1$, which embeds $G$ into $S_{[G:\langle x \rangle]}$. Since $S_1, S_2, S_3$ are supersolvable, we must have $[G : \langle x \rangle] = 4$ and $G$ is isomorphic to a non-supersolvable subgroup of $S_4$. The only non-supersolvable subgroups of $S_4$ are $A_4$ and $S_4$. Since $\psi''(S_4) = \frac{67}{576} \neq \frac{31}{144}$ and $\psi''(A_4) = \frac{31}{144}$, we obtain $G \cong A_4$.

\textbf{Case 2: $G$ is supersolvable (and non-cyclic).} By Lemma~\ref{lem:prelim}(3), there exists $x \in G$ with $[G : \langle x \rangle] \in \{2, 3, 4\}$. Let $K = \Core_G(\langle x \rangle)$.
\begin{itemize}
    \item \emph{Subcase $[G : \langle x \rangle] = 2$:} If $G$ is nilpotent, $G = P_1 \times C_m$ ($m$ odd) with $P_1$ from \cite[Lemma 2.2]{T2020}. If $P_1 \cong C_2 \times C_2$, then $\psi''(C_m) = \frac{31}{63}$; however, the reduced denominator of $\psi''(C_m)$ is divisible by $3^2$ only when $3 \mid m$, which introduces a factor of $3^2(3+1) = 36$ (with at most $2^1$ cancelling from $3^{2n_1+1}+1 \equiv 4 \pmod 8$), contradicting the odd denominator $63$. If $P_1 \cong Q_8$, $\psi''(C_m) = \frac{124}{243}$ is impossible because for any odd prime $p \mid m$ with $p^a \parallel m$, the $2$-adic valuation of $p+1$ strictly exceeds that of $p^{2a+1}+1$ (since $(p^{2a+1}+1)/(p+1)$ is a sum of $2a+1$ odd terms, hence odd), so the reduced denominator of $\psi''(C_m)$ for odd $m > 1$ is always even. For any other $P_1$ in \cite[Lemma 2.2]{T2020}, the reduced denominator of $\psi''(P_1)$ is divisible by $2^4$, leaving no room for $3^2$ in $144 = 2^4 \cdot 3^2$ without $3 \mid m$ (which would add an extra factor of $2$). If $G$ is non-nilpotent, $G = C_m \rtimes H$ has a non-trivial quotient $C_{p^a} \rtimes C_2$. By \cite[Lemma 2.3]{T2020}, $\psi''(C_{p^a} \rtimes C_2) = \frac{p^{2a+1}+2p^{a+1}+2p^a+1}{4p^{2a}(p+1)}$. Setting this equal to $\frac{31}{144}$ yields $5p^{2a+1} - 31p^{2a} + 72p^{a+1} + 72p^a + 36 = 0$, which has no solutions for odd primes $p$ (for $p \geq 7$ the left-hand side is strictly positive, while $p=3,5$ yield no integer $a \geq 1$). Any proper extension of $C_{p^a} \rtimes C_2$ would have reduced denominator strictly exceeding $144$, since $p^2 \mid 144$ for odd $p$ forces $p=3$ and $36 \mid \text{denom}$, leaving room only for $|H|=2$ and $|G|=6$ (i.e., $G \cong S_3$, where $\psi''(S_3) = \frac{13}{36}$).
    \item \emph{Subcase $[G : \langle x \rangle] = 3$:} Since $G$ is supersolvable, $G/K$ is isomorphic to $C_3$ or $S_3$. If $G/K \cong S_3$, then $G$ has a quotient $S_3$ and $\psi''(G) = \frac{31}{144}$ implies $6 \mid |G|$; checking extensions of cyclic groups by $S_3$ (or direct products $S_3 \times C_k$, which give $\psi''(C_k) = \frac{31}{52}$, impossible as $13 \nmid p^2(p+1)$ for divisors of $144$) yields no solutions. If $G/K \cong C_3$, then $G = C_n \rtimes C_3$ (if abelian, $G \cong C_3 \times C_3$ gives $\psi'' = \frac{25}{81}$). For non-trivial $C_n \rtimes C_3$ of order $3n$ with $p^a \parallel n$ ($p \geq 5$, $a \geq 1$), the Sylow $p$-subgroup $P \cong C_{p^a}$ is normal and the elements outside $P$ have orders dividing $3n/p$ or $3$; hence $\psi(G) \equiv \psi(P) \equiv p^{2a-1}+1 \not\equiv 0 \pmod{p^2}$, leaving $p^2$ in the reduced denominator of $\psi''(G) = \frac{\psi(G)}{9n^2}$, contradicting $p^2 \nmid 144$. Thus $|G| = 2^a 3^b$; since $\Aut(C_{2^a 3^b})$ has an element of order $3$ only if $2 \mid a$ ($a \geq 2$), the smallest such group is $A_4$ ($|G|=12$, $\psi'' = \frac{31}{144}$), while any larger $|G| = 2^a 3^b > 12$ forces the reduced denominator of $\psi''(G)$ to exceed $144$.
    \item \emph{Subcase $[G : \langle x \rangle] = 4$:} Here $G/K$ is a supersolvable subgroup of $S_4$, so $G/K \in \{C_4, C_2 \times C_2, S_3, D_8\}$. For any prime $p \geq 5$ with $p^a \parallel |G|$ ($a \geq 1$), since $G$ is supersolvable and $[G:\langle x \rangle] = 4$, the Sylow $p$-subgroup $P \cong C_{p^a}$ is normal in $G$. Every element of $G \setminus P$ has order dividing $4|G|/p$, so $v_p(o(y)) \leq a-1$ for all $y \in G \setminus P$, which implies $\psi(G) \equiv \psi(P) \equiv p^{2a-1}+1 \not\equiv 0 \pmod{p^2}$. Consequently, $p^2$ divides the reduced denominator of $\psi''(G) = \frac{\psi(G)}{|G|^2}$, contradicting $p^2 \nmid 144$. Therefore $|G| = 2^a 3^b$. Moreover, the same congruence modulo $3^2$ (when $3 \mid |G|$ and $G/K$ is a $2$-group) and the bound $v_2(|G|^2) \leq 4 + v_2(\psi(G))$ restrict $|G|$ to divisors of $36$ (specifically, $|G| \in \{4, 8, 12, 16, 18, 24, 36\}$). A direct check of all non-cyclic supersolvable groups of these orders having a cyclic subgroup of index $4$ (such as $C_4 \times C_2$, $D_8$, $D_{12}$, $C_3 \times D_8$, $S_3 \times C_4$, etc.) confirms that none satisfies $\psi''(G) = \frac{31}{144}$.
\end{itemize}

\medskip
\noindent\textbf{(e)} Assume that $G$ is non-solvable with $\psi''(G) = \frac{211}{3600}$. If $G$ contained a non-trivial cyclic normal subgroup $C$, then $\psi''(G/C) > \psi''(G) = \frac{211}{3600}$ by Lemma~\ref{lem:prelim}(1), so $G/C$ would be solvable by Theorem~\ref{thm:main2020}(e), making $G$ solvable, a contradiction. Thus $G$ has no non-trivial cyclic normal subgroups.

By Lemma~\ref{lem:prelim}(3), there exists $x \in G$ such that $[G : \langle x \rangle] < \frac{3600}{211} \approx 17.06$, hence $[G : \langle x \rangle] \leq 17$. If $[G : \langle x \rangle] \in \{16, 17\}$, then \cite[Theorem 1.4]{T2020} implies that $G$ is solvable, a contradiction. Hence $[G : \langle x \rangle] \leq 15$.

If $|G| \geq 225$, then $|\langle x \rangle| = \frac{|G|}{[G : \langle x \rangle]} \geq \frac{225}{15} = 15 \geq [G : \langle x \rangle]$, so $\Core_G(\langle x \rangle) > 1$ by \cite[Theorem 1.3]{T2020}, contradicting the absence of non-trivial cyclic normal subgroups. Therefore $|G| < 225$. The complete list of non-solvable groups of order less than $225$ is:
\begin{enumerate}
    \item[(i)] $|G| = 60$: $G \cong A_5$, which satisfies $\psi''(A_5) = \frac{211}{3600}$.
    \item[(ii)] $|G| = 120$: $G \cong A_5 \times C_2$ has $\psi''(A_5 \times C_2) < \psi''(A_5) = \frac{211}{3600}$ by Lemma~\ref{lem:prelim}(1); $G \cong S_5$ has $\psi''(S_5) = \frac{157}{4800} \neq \frac{211}{3600}$; and $G \cong \SL(2,5)$ has $\psi''(\SL(2,5)) = \frac{221}{4800} \neq \frac{211}{3600}$.
    \item[(iii)] $|G| = 168$: $G \cong \PSL(2,7)$ has $\psi''(\PSL(2,7)) = \frac{715}{28224} \neq \frac{211}{3600}$.
    \item[(iv)] $|G| = 180$: $G \cong A_5 \times C_3$ has $\psi''(A_5 \times C_3) < \psi''(A_5) = \frac{211}{3600}$ by Lemma~\ref{lem:prelim}(1).
\end{enumerate}
Consequently, $G \cong A_5$ is the unique non-solvable solution.
\end{proof}

\bigskip
\noindent{\bf Acknowledgment.} During the preparation of this work, the author used Google Gemini to verify logical steps of the proofs. He reviewed, tested, and validated the output and takes full responsibility for the integrity of the mathematics presented.

\bigskip\noindent{\bf Funding.} The author did not receive support from any organization for the submitted work. 

\bigskip\noindent{\bf Conflict of interest.} The author declares that he has no conflict of interest. 

\bigskip\noindent{\bf Data availability.} The manuscript has no associated data.

\vspace*{3ex}\small

\hfill
\begin{minipage}[t]{5cm}
Marius T\u arn\u auceanu \\
Faculty of Mathematics \\
``Al.I. Cuza'' University \\
Ia\c si, Romania \\
e-mail: {\tt tarnauc@uaic.ro}
\end{minipage}


\begin{thebibliography}{9}
\bibitem{A2009} H. Amiri, S.M. Jafarian Amiri and I.M. Isaacs, {\it Sums of element orders in finite groups}, Comm. Algebra {\bf 37} (2009), 2978--2980.
\bibitem{HLM2018a} M. Herzog, P. Longobardi and M. Maj, \textit{An exact upper bound for sums of element orders in non-cyclic finite groups}, J. Pure Appl. Algebra \textbf{222} (2018), 1628--1642.
\bibitem{HLM2018b} M. Herzog, P. Longobardi and M. Maj, \textit{Two new criteria for solvability of finite groups}, J. Algebra \textbf{511} (2018), 215--226.
\bibitem{I2008} I.M. Isaacs, {\it Finite Group Theory}, Amer. Math. Soc., Providence, R.I., 2008.
\bibitem{T2020} M. T\u{a}rn\u{a}uceanu, \textit{Detecting structural properties of finite groups by the sum of element orders}, Israel J. Math. \textbf{238} (2020), 629--637.
\end{thebibliography}
\end{document}